\documentclass[12pt,reqno]{amsart}

\usepackage[a4paper,margin=1in]{geometry}
\usepackage{mathtools,booktabs,array}
\usepackage[T1]{fontenc}
\usepackage{libertinus,libertinust1math}
\usepackage[hidelinks]{hyperref}

\theoremstyle{plain}
\newtheorem{lemma}{Lemma}
\newtheorem{prop}{Proposition}
\newtheorem{thm}{Theorem}
\newtheorem{conj}{Conjecture}

\title{Interval structure and relative scales of L\"uroth sumsets}
\author{Ying Wai Lee}

\begin{document}
\begin{abstract}
    L\"uroth sets arise from digit restrictions in L\"uroth expansions and provide natural examples of coding sets of countable affine iterated function systems. Building on the recent work of Gravgaard--Lee and Davis, this paper investigates how the interval structure of L\"uroth sumsets depends on the relative scales of the summands. A general covering principle is developed to establish interval inclusions through cylinder refinement with controlled relative scales and to accommodate non-compact coding sets. Applying this principle to L\"uroth sumsets determines the exact left endpoint of a maximal interval, sharp criteria for weighted sumsets to be intervals, and quantitative interval inclusions for arbitrary positive weights and unequal lower digit bounds.
\end{abstract}
\maketitle

\section{Introduction}

Restricting the digits in number expansions gives rise to fractal sets whose arithmetic and geometric properties connect number theory, fractal geometry and dynamical systems. A classical example~\cite{Randolph,Steinhaus} is the middle-thirds Cantor set $C_{1/3}$, which has zero Lebesgue measure and Hausdorff dimension $\log 2/\log 3$, yet satisfies
\begin{align*}
    C_{1/3}+C_{1/3}=[0,2].
\end{align*}
Define, for any $A,B\subseteq\mathbb{R}$ and $\lambda>0$, the weighted sumset
\begin{align*}
    \lambda A+B\coloneqq\{\lambda a+b:a\in A,\ b\in B\}.
\end{align*}
Natural questions include which intervals are contained in weighted sumsets, under what conditions it is itself an interval, and how its interval structure depends on the relative scales of the summands.

Questions concerning the interval structure of sumsets have been extensively studied in the context of regular continued fractions. Define, for any $k\in\mathbb{N}$, $F_{\leq k}$ to be the set of irrational numbers in $[0,1)$ whose regular continued fraction expansions have all partial quotients at most $k$. Hall~\cite{Hall} proved that $F_{\leq4}+F_{\leq4}$ is an interval of length greater than one. Hlavka~\cite{Hlavka} considered unequal bounds and sums of multiple sets, while Divi\v{s}~\cite{Divis} established the optimality of several bounds on the partial quotients of the summands. Astels~\cite{AstelsThickness,Astels,Astels2002} developed general criteria for interval formation in sums of Cantor sets in terms of the thickness of the summands.

Define, for any $k\in\mathbb{N}$, $F_{\geq k}$ to be the set of real numbers in $[0,1)$ whose finite or infinite regular continued fraction expansions have all partial quotients at least $k$, including $0$. Cusick~\cite{Cusick} proved that $F_{\geq2}+F_{\geq2}=[0,1]$, and Cusick--Lee~\cite{CusickLee} showed that every number in $[0,1]$ can be expressed as a sum of $k$ elements of $F_{\geq k}$. More recently, Shulga~\cite{Shulga} established that for any $k\in\mathbb{N} \setminus\{1\}$,
\begin{align*}
    \left[0,\frac{1}{k-1} \right]
    \subseteq F_{\geq k}+F_{\geq k},
\end{align*}
thereby disproving a conjecture of Cusick, and obtained further results for unequal lower bounds. Gayfulin--Nesharim~\cite{GayfulinNesharim} further investigated the properties of the summands arising from the construction introduced by Shulga.

The present paper addresses analogous questions about the interval structure of sumsets arising from L\"uroth expansions. For any $x\in(0,1]$, there exists a unique sequence $(d_n)_{n\in\mathbb{N}}$ of integers at least $2$ such that
\begin{align*}
    x=[d_1,d_2,\ldots]
    =\sum_{n=1}^{\infty} \frac{1}{d_n} \prod_{j=1}^{n-1} \frac{1}{d_j(d_j-1)}.
\end{align*}
The inverse branches of the associated L\"uroth map~\cite{DajaniKraaikamp} admit affine extensions to $\mathbb{R}$. Define, for any $d\in\mathbb{N} \setminus\{1\}$, $f_d\colon\mathbb{R} \to\mathbb{R}$ by, for any $x\in\mathbb{R}$,
\begin{align*}
    f_d(x)\coloneqq\frac{1}{d}+\frac{x}{d(d-1)}.
\end{align*}
In contrast to positional expansions, whose inverse branches share a common contraction ratio, and continued fractions, whose inverse branches are nonlinear, L\"uroth expansions give rise to affine systems with digit-dependent contraction ratios. Digit restrictions therefore lead naturally to coding sets of finite or countable affine iterated function systems.

For subsets $A,B\subseteq\mathbb{R}$, the notation $A\equiv B\pmod1$ means that $A+\mathbb Z=B+\mathbb Z$. Define, for any $k\in\mathbb{N} \setminus\{1\}$,
\begin{align*}
    L_{\leq k}
    &\coloneqq\left\{[d_1,d_2,\ldots]:(d_n)_{n\in\mathbb{N}} \in\{2,\ldots,k\}^\mathbb{N} \right\},\\
    L_{\geq k}
    &\coloneqq\left\{[d_1,d_2,\ldots]:(d_n)_{n\in\mathbb{N}} \in\{k,k+1,\ldots\}^\mathbb{N} \right\}.
\end{align*}

Brouwer~\cite[(6.1)]{Brouwer} proposed the L\"uroth analogue $L_{\leq4}+L_{\leq4} \equiv\mathbb{R} \pmod1$, and outlined an approach based on the method of Hall~\cite{Hall}. Gravgaard--Lee~\cite{GL} established the proposed L\"uroth analogue and systematically investigated modulo-one decompositions and Hausdorff dimensions of L\"uroth sets and L\"uroth sumsets. The work of Gravgaard--Lee led to the following three conjectures.

\begin{conj}[{\cite[Conjecture~2.2]{GL}}]\label{conj:1}
    $L_{\leq3}+L_{\leq4} \equiv\mathbb{R} \pmod1$.
\end{conj}

\begin{conj}[{\cite[Conjecture~2.6]{GL}}]\label{conj:2}
    For any $k\in\mathbb{N} \setminus\{1\}$, $L_{\leq k}+L_{\geq k} \equiv\mathbb{R} \pmod1$.
\end{conj}

\begin{conj}[{\cite[Conjecture~2.12]{GL}}]\label{conj:3}
    For any $k\in\mathbb{N} \setminus\{1\}$, $L_{\geq k}+L_{\geq k}$ contains an interval of positive length.
\end{conj}

Davis~\cite{Davis3,Davis1,Davis2} subsequently proved all three conjectures, obtained explicit information on the interval structure of the sumsets involved in these conjectures, and formalised the proofs in Lean~4.

The purpose of this paper is to investigate the interval structure of L\"uroth sumsets beyond the unweighted results of Gravgaard--Lee and Davis, with particular emphasis on the dependence of the interval structure on the relative scales of the summands. Substantially stronger weighted versions of the latter two conjectures also hold.

Relative scales arise naturally even in the study of unweighted sumsets. Under cylinder refinement, the relative weight evolves according to the contraction ratios of the two cylinders.

To study the evolution of relative weights under cylinder refinement, a general covering principle is established for weighted sums of coding sets of countable affine iterated function systems. The principle reduces the problem of proving interval inclusions to that of constructing coverings under cylinder refinement with controlled relative scales. By ensuring that the successive refinements determine admissible infinite codings in every summand, the covering principle establishes inclusions in the sumsets themselves rather than merely in their closures.

The covering approach is related to the renormalisation of relative configurations of affine Cantor sets~\cite{MoreiraPourbarat} and to the finite covering method employed by Davis~\cite{Davis1}. The present formulation of the covering principle accommodates non-compact coding sets and weighted sums of an arbitrary finite number of summands, providing a unified framework for the study of the interval structure of L\"uroth sumsets. The application of the covering principle to L\"uroth sumsets yields exact interval endpoints, sharp criteria for weighted sumsets to be intervals, and quantitative interval inclusions for arbitrary positive weights and unequal lower digit bounds.

\section{Main results} \label{sec:main}

\begin{thm} \label{thm:1}
    The maximal interval containing $2$ in $L_{\leq3}+L_{\leq4}$ is
    \begin{align*}
        \left[\frac{7405}{10344},2\right].
    \end{align*}
\end{thm}

Theorem~\ref{thm:1} extends the result of Davis~\cite{Davis1}, which resolved Conjecture~\ref{conj:1}. The theorem refines the previous description of the interval structure by Gravgaard--Lee and Davis. In particular, the theorem determines the exact left endpoint of the maximal interval containing the upper endpoint of the sumset.

\begin{thm} \label{thm:2}
    For any $k\in\mathbb{N} \setminus\{1\}$ and $\lambda>0$,
    \begin{align*}
        \lambda L_{\leq k}+L_{\geq k}
        =\left(\frac{\lambda(k-1)}{k(k-1)-1},\lambda+\frac{k-1}{k(k-1)-1} \right]
    \end{align*}
    if and only if either $k=2$ or
    \begin{align*}
        \frac{1}{k(k+1)} \leq\lambda\leq2.
    \end{align*}
\end{thm}

Theorem~\ref{thm:2} extends the result of Davis~\cite{Davis2}, which resolved Conjecture~\ref{conj:2}. The theorem characterises exactly when the weighted sumset is an interval in terms of the relative scales of the summands. The weight conditions are both necessary and sufficient, with the sufficiency direction already implicit in the direct interval-refinement argument introduced by Davis~\cite{DavisRefinement}.

\begin{thm} \label{thm:3}
    For any $k_1,k_2\in\mathbb{N} \setminus\{1\}$ and $\lambda>0$,
    \begin{align*}
        \left(0,\frac{\lambda+1}{\sqrt{(k_1+k_2-4+\lambda)\left(k_1+k_2-4+1/\lambda\right)}} \right]
        \subseteq
        \lambda L_{\geq k_1}+L_{\geq k_2}.
    \end{align*}
\end{thm}

Theorem~\ref{thm:3} extends the result of Davis~\cite{Davis3}, which resolved Conjecture~\ref{conj:3}. The theorem provides quantitative interval inclusions for arbitrary positive weights and possibly unequal lower digit bounds. In the unweighted case with equal lower digit bounds, the theorem improves the previously known bound. Proposition~\ref{prop:direct-bound} provides a further improvement for larger common lower digit bounds.

\section{Covering principles} \label{sec:cover}

Let $m\in\mathbb{N}$ and for any $i\in\{1,\ldots,m\}$, $\mathcal{A}_i$ be a nonempty countable set.
Let, for any $i\in\{1,\ldots,m\}$ and $a\in\mathcal{A}_i$, $\phi_{i,a} \colon\mathbb{R} \to\mathbb{R}$ be an affine map.
Suppose there exist $(b_{i,a})_{i\in\{1,\ldots,m\},a\in\mathcal{A}_i} \subseteq\mathbb{R}$ and $(r_{i,a})_{i\in\{1,\ldots,m\},a\in\mathcal{A}_i} \subseteq(0,1)$ such that for any $i\in\{1,\ldots,m\}$, $\sup_{a\in\mathcal{A}_i}|b_{i,a}|<+\infty$, $\sup_{a\in\mathcal{A}_i}r_{i,a}<1$ and for any $a\in\mathcal{A}_i$ and $x\in\mathbb{R}$, $\phi_{i,a}(x)=b_{i,a}+r_{i,a}x$.
Define, for any $i\in\{1,\ldots,m\}$, $\phi_{i,\emptyset} \colon\mathbb{R} \to\mathbb{R}$ to be the identity function on $\mathbb{R}$ and for any $n\in\mathbb{N}$ and $u=(u_1,\ldots,u_n)\in{\mathcal{A}_i}^n$, $\phi_{i,u} \colon\mathbb{R} \to\mathbb{R}$ by, for any $x\in\mathbb{R}$, $ \phi_{i,u}(x) \coloneqq\left(\phi_{i,u_1} \circ\cdots\circ\phi_{i,u_n} \right)(x)$.
Define, for any $i\in\{1,\ldots,m\}$, $a_{i,\emptyset}=0$ and $r_{i,\emptyset}=1$ and for any $n\in\mathbb{N}$ and $u=(u_1,\ldots,u_n)\in{\mathcal{A}_i}^n$,
\begin{align*}
    a_{i,u}=\sum_{k=1}^nb_{i,u_k} \prod_{j=1}^{k-1}r_{i,u_j}, \qquad
    r_{i,u}=\prod_{k=1}^nr_{i,u_k}.
\end{align*}
Thus, for any $i\in\{1,2,\ldots,m\}$, $n\in\mathbb{N}$, $u=(u_1,\ldots,u_n)\in{\mathcal{A}_i}^n$ and $x\in\mathbb{R}$, $\phi_{i,u}(x)=a_{i,u}+r_{i,u}x$.

Define, for any $i\in\{1,\ldots,m\}$, $\omega=(\omega_n)_{n\in\mathbb{N}} \in{\mathcal{A}_i}^\mathbb{N}$ and $n\in\mathbb{N}$, $\omega|_n\coloneqq(\omega_1,\ldots,\omega_n)$ to be the length-$n$ prefix of $\omega$. Since, for any $i\in\{1,\ldots,m\}$, $(\phi_{i,a})_{a\in\mathcal{A}_i}$ is uniformly contracting and has uniformly bounded translations, one obtains that for any $\omega\in{\mathcal{A}_i}^{\mathbb{N}}$, $\lim_{n\to+\infty}a_{i,\omega|_n}$ exists in $\mathbb{R}$. Define, for any $i\in\{1,\ldots,m\}$, the coding set $K_i$ of $(\phi_{i,a})_{a\in\mathcal{A}_i}$ by
\begin{align*}
    K_i
    \coloneqq\left\{\lim_{n\to+\infty}a_{i,\omega|_n}:
    \omega\in{\mathcal{A}_i}^{\mathbb{N}} \right\} \subseteq\mathbb{R}.
\end{align*}
One verifies that for any $i\in\{1,\ldots,m\}$, $K_i$ is bounded, 
\begin{align} \label{eq:coding-identity}
    K_i=\bigcup_{a\in\mathcal A_i} \phi_{i,a}(K_i),
\end{align}
and if $\mathcal{A}_i$ is finite, $K_i$ is compact.

Define, for any $\lambda=(\lambda_1,\ldots,\lambda_m)\in(0,+\infty)^m$, the weighted sumset $S_\lambda$ of $(K_i)_{i\in\{1,\ldots,m\}}$ by
\begin{align*}
    S_\lambda\coloneqq\sum_{i=1}^m \lambda_iK_i.
\end{align*}
Define, for any set $A$, $A^*\coloneqq\{\emptyset\} \cup\bigcup_{n\in\mathbb{N}}A^n$. Define the set of word tuples $\mathcal{W} \coloneqq\prod_{i=1}^m{\mathcal{A}_i}^*$ and for any $\lambda\in(0,+\infty)^m$, $A_\lambda\colon\mathcal{W} \to\mathbb{R}$ and the weight map $\overline{\lambda} \colon\mathcal{W} \to(0,+\infty)^m$ by, for any $u=(u_1,\ldots,u_m)\in\mathcal{W}$,
\begin{align*}
    A_\lambda(u)\coloneqq\sum_{i=1}^m \lambda_i a_{i,u_i},\qquad
    \overline{\lambda}(u)\coloneqq\left(\lambda_1 r_{1,u_1},\ldots,\lambda_m r_{m,u_m} \right).
\end{align*}
By~\eqref{eq:coding-identity}, for any $\lambda\in(0,+\infty)^m$ and $u=(u_1,\ldots,u_m)\in\mathcal{W}$,
\begin{align} \label{eq:affine}
    A_\lambda(u)+S_{\overline{\lambda}(u)}=\sum_{i=1}^m \lambda_i\phi_{i,u_i}(K_i)\subseteq S_\lambda.
\end{align}

The following lemma gives an absolute-scale covering criterion for weighted sums of affine coding sets.

\begin{lemma} \label{lem:cover}
    Let $\Lambda\subseteq(0,+\infty)^m$ and for any $\lambda\in\Lambda$, $T_\lambda\subseteq\mathbb{R}$. Suppose
    \begin{align} \label{eq:T-uniformly-bounded}
        \sup_{\lambda\in\Lambda} \sup_{t\in T_\lambda}
        \frac{|t|}{\|\lambda\|_1}
        <+\infty.
    \end{align}
    Suppose there exists $\theta\in(0,1)$ such that for any $\lambda\in\Lambda$, there exists $\mathcal{R}_\lambda\subseteq\mathcal{W}$ such that
    \begin{align} \label{eq:absolute-cover}
        T_\lambda\subseteq
        \bigcup_{u\in\mathcal{R}_\lambda}
        \bigl(A_\lambda(u)+T_{\overline{\lambda}(u)} \bigr),
    \end{align}
    and for any $u\in\mathcal{R}_\lambda$, $\overline{\lambda}(u)\in\Lambda$ and $\|\overline{\lambda}(u)\|_1\leq\theta\|\lambda\|_1$.
    Then for any $\lambda\in\Lambda$, $T_\lambda\subseteq S_\lambda$.
\end{lemma}

\begin{proof}
    Pick any $\lambda\in \Lambda$ and $t\in T_\lambda$. Define $\lambda_0\coloneqq \lambda$ and $t_0\coloneqq t$. By~\eqref{eq:absolute-cover}, for any $n\in\mathbb{N}$, there exists $u_n\in\mathcal{R}_{\lambda_{n-1}}$ such that $\lambda_n\coloneqq\overline{\lambda_{n-1}}(u_n)$, $t_n\in T_{\lambda_n}$ and $t_{n-1}=A_{\lambda_{n-1}}(u_n)+t_n$. Define $U_0\coloneqq(\emptyset,\ldots,\emptyset)\in\mathcal{W}$ and for any $n\in\mathbb{N}$, $U_n=(U_{n,1},U_{n,2},\ldots,U_{n,m})$ to be the coordinatewise concatenation of $U_{n-1}$ and $u_n$. 
    
    One obtains from the affine composition identities that $t=A_\lambda(U_n)+t_n$ and for any $n\in\mathbb{N}$, $\lambda_n=\overline{\lambda}(U_n)$. By the uniform contraction condition, one obtains from~\eqref{eq:T-uniformly-bounded} that $\lim_{n\to+\infty}t_n=0$. Note that for any $i\in\{1,\ldots,m\}$, $\lim_{n\to+\infty}r_{i,U_{n,i}}=\lim_{n\to+\infty}{\lambda_{n,i}}/{\lambda_i}=0$ and $(U_{n,i})_{n\in\mathbb{N}}$ forms a nested sequence of prefixes. Hence, for any $i\in\{1,\ldots,m\}$, the lengths of the words $(U_{n,i})_{n\in\mathbb{N}}$ are unbounded, and the nested prefixes $(U_{n,i})_{n\in\mathbb{N}}$ determine a unique infinite word $\omega_i\in\mathcal{A}_i^{\mathbb{N}}$.
    
    Define, for any $i\in\{1,\ldots,m\}$, $x_i\coloneqq\lim_{n\to+\infty}a_{i,U_{n,i}} \in K_i$. One obtains
    \begin{align*}
        t
        =\lim_{n\to\infty}A_\lambda(U_n)
        =\sum_{i=1}^m\lambda_i x_i\in S_\lambda.
    \end{align*}
\end{proof}

Define, for any $\lambda\in(0,+\infty)^{m-1} \times\{1\}$ and $u\in\mathcal{W}$, 
\begin{align*}
    \mu_{\lambda;u}
    \coloneqq\frac{\overline{\lambda}(u)}{r_{m,u_m}}
\end{align*}
and $\mathcal{G}_{\lambda;u} \colon\mathbb{R} \to\mathbb{R}$ by, for any $t\in\mathbb{R}$,
\begin{align*}
    \mathcal{G}_{\lambda;u}(t)
    \coloneqq A_\lambda(u)+r_{m,u_m}t.
\end{align*}
One obtains from~\eqref{eq:affine} that for any $\lambda=(\lambda_1,\ldots,\lambda_m)\in(0,+\infty)^{m-1} \times\{1\}$ and $u\in\mathcal{W}$,
\begin{align} \label{eq:relative-affine}
    \mathcal{G}_{\lambda;u}(S_{\mu_{\lambda;u}})
    =\sum_{i=1}^m\lambda_i\phi_{i,u_i}(K_i)
    \subseteq S_\lambda.
\end{align}

The following lemma gives a relative-scale version of the absolute-scale covering criterion, allowing the evolution of the relative weights to be studied independently of the overall scale.

\begin{lemma} \label{lem:relative-cover}
    Let $\Lambda\subseteq(0,+\infty)^{m-1} \times\{1\}$ and for any $\lambda\in\Lambda$, $T_\lambda\subseteq\mathbb{R}$ and $\mathcal{R}_\lambda\subseteq\mathcal{W}$. 
    
    Suppose~\eqref{eq:T-uniformly-bounded} holds and for any $\lambda\in\Lambda$ and $u\in\mathcal{R}_\lambda$, $\mu_{\lambda;u} \in\Lambda$. Suppose that for any $\lambda\in\Lambda$,
    \begin{align} \label{eq:relative-cover}
        T_\lambda\subseteq
        \bigcup_{u\in\mathcal{R}_\lambda}
        \mathcal{G}_{\lambda;u}\left(T_{\mu_{\lambda;u}}\right).
    \end{align}
    Suppose
    \begin{align} \label{eq:relative-contraction}
        \inf_{\lambda\in\Lambda,u\in\mathcal{R}_\lambda} \frac{1}{\|\lambda\|_1} \sum_{\{i\in\{1,\ldots,m\}:u_i\neq\emptyset\}} \lambda_i>0.
    \end{align}
    Then for any $\lambda\in\Lambda$, $T_\lambda\subseteq S_\lambda$.
\end{lemma}

\begin{proof}
    Define $\widehat\Lambda\coloneqq\{s\lambda:s>0,\ \lambda\in\Lambda\}$ and for any $c=(c_1,\ldots,c_m)\in\widehat\Lambda$, $\widehat{T}_{c} \coloneqq c_mT_{c/c_m}$ and $\widehat{\mathcal{R}}_{c} \coloneqq\mathcal{R}_{c/c_m}$. Pick any $c\in \widehat\Lambda$ and $u\in\widehat{\mathcal{R}}_c$. There exist $s>0$ and $\lambda\in\Lambda$ such that $c=s\lambda$.
    One obtains
    \begin{align*}
        \overline{c}(u)=sr_{m,u_m} \mu_{\lambda;u} \in\widehat\Lambda.
    \end{align*}
    By~\eqref{eq:relative-cover}, one obtains
    \begin{align*}
        \widehat T_c\subseteq
        \bigcup_{u\in\widehat{\mathcal{R}}_c}
        \left(A_c(u)+\widehat T_{\overline c(u)} \right).
    \end{align*}
    Since for any $i\in\{1,\ldots,m\}$, if $u_i\neq\emptyset$ then $r_{i,u_i} \leq\max_{j\in\{1,\ldots,m\}} \sup_{a\in\mathcal A_j}r_{j,a}$, one obtains
    \begin{align*}
        \|\overline c(u)\|_1
        &\leq\|c\|_1
        -\left(1-\max_{i\in\{1,\ldots,m\}} \sup_{a\in\mathcal A_i}r_{i,a} \right)\sum_{\{i\in\{1,\ldots,m\}:u_i\neq\emptyset\}}c_i\\
        &\leq\left(1-\left(1-\max_{i\in\{1,\ldots,m\}} \sup_{a\in\mathcal A_i}r_{i,a} \right)\inf_{\lambda\in\Lambda,u\in\mathcal{R}_\lambda} \frac{1}{\|\lambda\|_1} \sum_{\{i\in\{1,\ldots,m\}:u_i\neq\emptyset\}} \lambda_i\right)\|c\|_1.
    \end{align*}
    By applying Lemma~\ref{lem:cover}, the result follows.
\end{proof}

Suppose that either of the following conditions holds:
\begin{enumerate}
    \item for any $\lambda\in\Lambda$ and $u\in\mathcal{R}_\lambda$, all coordinates of $u$ are nonempty; or
    \item for any $\lambda\in\Lambda$ and $u\in\mathcal{R}_\lambda$, at least one coordinate of $u$ is nonempty, and
    \begin{align*}
        M\coloneqq\sup_{\lambda\in\Lambda}
        \frac{\max_i\lambda_i}{\min_i\lambda_i}<+\infty.
    \end{align*}
\end{enumerate}
Then~\eqref{eq:relative-contraction} holds under either of the two stated conditions. Indeed, the ratio in~\eqref{eq:relative-contraction} equals $1$ under the first condition and is bounded below by $1/(1+(m-1)M)$ under the second condition. In particular, if $\Lambda$ is relatively compact in $(0,+\infty)^{m-1} \times\{1\}$ and, for any $\lambda\in\Lambda$ and $u\in\mathcal{R}_\lambda$, at least one coordinate of $u$ is nonempty, then the second condition is satisfied.

The following lemma gives a quantitative interval-inclusion criterion for sums of an interval and a countable affine coding set with ordered cylinder hulls.

\begin{lemma} \label{lem:thickening}
    Let $(a_d)_{d\in\mathbb N}$ and $(r_d)_{d\in\mathbb N}$ be sequences in $\mathbb{R}$ and $(0,1)$, respectively. Suppose that $\sup_{d\in\mathbb N}|a_d|<+\infty$ and $\sup_{d\in\mathbb N}r_d<1$. Define, for any $d\in\mathbb N$, $\psi_d\colon\mathbb{R} \to\mathbb{R}$ by, for any $x\in\mathbb{R}$,
    \begin{align*}
        \psi_d(x)\coloneqq a_d+r_dx.
    \end{align*}
    Let $B$ be the coding set of $(\psi_d)_{d\in\mathbb N}$. Suppose $\inf B=0$. Define $p\coloneqq\sup B$ and for any $d\in\mathbb N$,
    \begin{align*}
        b_d\coloneqq a_d+r_dp,\qquad
        g_d\coloneqq a_d-b_{d+1}.
    \end{align*}
    Suppose that, for any $d\in\mathbb N$, $g_d\geq0$. Define, for any $h>0$, 
    \begin{align*}
        D_h\coloneqq
        \min\left\{d\in\mathbb{N}:\sup_{j\in\{d,d+1,\ldots\}}g_j\leq h\right\}.
    \end{align*}
    For any $h>0$, if $h\geq\sup_{d\in\mathbb N}g_d\sup_{d\in\{D_h,D_h+1,\ldots\}}r_d$ then $(0,h+b_{D_h}]\subseteq(0,h]+B$.
\end{lemma}

\begin{proof}
    By~\eqref{eq:coding-identity}, $\inf_{d\in\mathbb N}a_d=0$ and $\sup_{d\in\mathbb N}b_d=p$. Since for any $d\in\mathbb{N}$, $0\leq a_{d+1} \leq b_{d+1} \leq a_d\leq b_d$, one obtains that $b_1=p$ and $\lim_{d\to\infty}a_d=\lim_{d\to\infty}g_d=0$. Thus, for any $h>0$, $D_h$ exists. Since $p=b_1=a_1+r_1p$, $p=\lim_{n\to\infty} \psi_1^n(0)\in B$.
    
    Define, for any $h>0$, $U_h\coloneqq(0,h]+B$ and $I_h\coloneqq(0,h+p]$. Since $\inf B=0$ and $p=\max B$, one obtains that for any $h\geq p$, one has $U_h=I_h$.
    By~\eqref{eq:coding-identity},
    \begin{align*}
        U_h
        =\bigcup_{d\in\mathbb N} \left(a_d+r_dU_{h/r_d} \right).
    \end{align*}
    Define $G\coloneqq\sup_{d\in\mathbb{N}}g_d$ and $\rho\coloneqq\sup_{d\in\mathbb{N}}r_d<1$.
    
    Pick any $s>0$. Suppose $s\geq G$. Since for any $d\in\mathbb{N}$, $s+b_{d+1} \geq a_d$,
    one obtains
    \begin{align*}
        I_s
        =\bigcup_{d\in\mathbb N} \left(a_d,s+b_d\right]
        =\bigcup_{d\in\mathbb N} \left(a_d+r_dI_{s/r_d} \right).
    \end{align*}
    Since $\rho<1$, there exists $n\in\mathbb N$ such that $s\rho^{-n} \geq p$. For any $(d_1,\ldots,d_n)\in\mathbb{N}^n$, one has
    \begin{align*}
        \frac{s}{r_{d_1} \cdots r_{d_n}}
        \geq s\rho^{-n} \geq p.
    \end{align*}
    Note that for any $d\in\mathbb N$, $s/r_d\geq s\geq G$. By iterating the preceding recursive identities $n$ times, one obtains $U_s=I_s$.
    
    Pick any $h>0$. Suppose $h\geq G\sup_{d\in\{D_h,D_h+1,\ldots\}}r_d$. Then for any $d\in\{D_h,D_h+1,\ldots\}$, $h/r_d\geq G$ and $U_{h/r_d}=I_{h/r_d}$. By the definition of $D_h$, one obtains
    \begin{align*}
        \left(0,h+b_{D_h} \right]
        =\bigcup_{d\geq D_h} \left(a_d,h+b_d\right]
        =\bigcup_{d\geq D_h} \left(a_d+r_dU_{h/r_d} \right)
        \subseteq U_h.
    \end{align*}
\end{proof}

For any $k\in\mathbb{N} \setminus\{1\}$, the L\"uroth sets $L_{\leq k}$ and $L_{\geq k}$ are the coding sets for $(f_d)_{d\in\{2,\ldots,k\}}$ and $(f_d)_{d\in\{k,k+1,\ldots\}}$, respectively. Define $f_\emptyset$ to be the identity function on $\mathbb{R}$ and for any $n\in\mathbb{N}$ and $u=(u_1,\ldots,u_n)\in(\mathbb{N} \setminus\{1\})^n$, $f_u\colon\mathbb{R} \to\mathbb{R}$ by, for any $x\in\mathbb{R}$,
\begin{align*}
    f_u(x)
    \coloneqq(f_{u_1} \circ\cdots\circ f_{u_n})(x).
\end{align*}

Define $a_\emptyset\coloneqq0$, $r_\emptyset\coloneqq1$ and for any $n\in\mathbb{N}$ and $u=(u_1,\ldots,u_n)\in(\mathbb{N} \setminus\{1\})^n$,
\begin{align*}
    a_u\coloneqq\sum_{i=1}^{n} \frac{1}{u_i}
    \prod_{j=1}^{i-1} \frac{1}{u_j(u_j-1)}, \qquad
    r_u\coloneqq\prod_{i=1}^{n} \frac{1}{u_i(u_i-1)}.
\end{align*}
Define, for any $d\in\mathbb{N} \setminus\{1\}$, 
\begin{align*}
    a_d\coloneqq a_{(d)}=\frac1d,\qquad
    r_d\coloneqq r_{(d)}=\frac1{d(d-1)}.
\end{align*}
One obtains that for any $n\in\mathbb{N}$, $u=(u_1,\ldots,u_n)\in(\mathbb{N} \setminus\{1\})^n$ and $d\in\mathbb{N} \setminus\{1\}$,
\begin{align} \label{eq:word-recurrences}
    a_{(u,d)}=a_u+\frac{r_u}{d},\qquad r_{(u,d)}=\frac{r_u}{d(d-1)},
\end{align}
and for any $x\in\mathbb{R}$, $f_u(x)=a_u+r_ux$.

Define, for any $k\in\mathbb{N} \setminus\{1\}$,
\begin{align*}
    p_k\coloneqq\frac{k-1}{k(k-1)-1}.
\end{align*}
Note that $f_2(1)=1$ and for any $k\in\mathbb{N} \setminus\{1\}$, $f_k(p_k)=p_k$. One verifies that for any $k\in\mathbb{N} \setminus\{1\}$ and $d\in\{2,\ldots,k\}$, $f_d([p_k,1])\subseteq[p_k,1]$ and $L_{\leq k} \subseteq[p_k,1]$, for any $d\in\{k,k+1,\ldots\}$, $f_d([0,p_k])\subseteq(0,p_k]$ and $L_{\geq k} \subseteq(0,p_k]$.
Since $\lim_{d\to\infty}p_d=0$, one obtains that 
\begin{align} \label{eq:extrema}
    \min L_{\leq k}=p_k,\qquad
    \max L_{\leq k}=1,\qquad
    \inf L_{\geq k}=0,\qquad
    \max L_{\geq k}=p_k.
\end{align}

\section{Proof of Theorem~\ref{thm:1}}

The left endpoint of the maximal interval can be expressed as the sum of two eventually periodic L\"uroth expansions
\begin{align*}
    \frac{7405}{10344}
    =[3,\overline{3,2,3,3}]+[4,2,\overline{3,4,3}].
\end{align*}
The repeating words form the periodic configuration $((3,2,3,3),(3,4,3))$. A finite covering construction at the relative weights $1,4/3,4$ establishes the claimed interval inclusion in $L_{\leq3}+L_{\leq4}$. The periodic configuration yields a sequence of gaps accumulating at the left endpoint $7405/10344$, thereby establishing the maximality of the interval.

Define, for any $\lambda>0$, $S_\lambda\coloneqq\lambda L_{\leq 3}+L_{\leq 4}$. The following proposition establishes the finite cylinder coverings that yield the interval inclusions for the relative weights $1$, $4/3$ and $4$.

\begin{prop} \label{prop:three}
    One has
    \begin{align*}
        I_1\coloneqq \left[\frac{7405}{10344},2\right]&\subseteq S_1,\qquad
        I_{4/3} \coloneqq \left[\frac{4}{3},\frac{7}{3} \right]\subseteq S_{4/3},\qquad
        I_4\coloneqq\left[\frac{940}{431},3\right]\subseteq S_4.
    \end{align*}
\end{prop}

\begin{proof}
    Define $\Lambda\coloneqq\{1,4/3,4\}$ and for any $\lambda\in\Lambda$, $\mathcal{R}_\lambda$ to be the set of pairs listed in Table~\ref{tab:three}. Note that $\Lambda$ is finite and for any $\lambda\in\Lambda$ and $(u,v)\in\mathcal{R}_\lambda$, $(u,v)\neq(\emptyset,\emptyset)$ and $\lambda r_u/r_v\in\Lambda$. By Lemma~\ref{lem:relative-cover}, it suffices to prove that for any $\lambda\in\Lambda$,
    \begin{align} \label{eq:finite-cover}
        I_\lambda\subseteq
        \bigcup_{(u,v)\in\mathcal{R}_\lambda}
        \mathcal{G}_{(\lambda,1);(u,v)} \left(I_{\lambda r_u/r_v} \right).
    \end{align}
    
    \begin{table}[htbp]
    \centering
    \begin{tabular}{@{}c*{3}{>{\centering\arraybackslash}p{0.27\linewidth}}@{}}
    \toprule
     & $\mathcal{R}_1$ & $\mathcal{R}_{4/3}$ & $\mathcal{R}_4$\\
    $i$ & $(u_i,v_i)=$ & $(u_i,v_i)=$ & $(u_i,v_i)=$\\
    \midrule
    1 & $((3),(4,2))$ & $((3,2),(2,3))$ & $((3,2,3,3),(3,4,3))$ \\
    2 & $((3,2),(4))$ & $((2),(3))$ & $((3,2,2,3,2,3,2),(4,4,3))$ \\
    3 & $((3),(3))$ & $((3,2,2),(2,2,3))$ & $((3,2,3),(3,4))$ \\
    4 & $((2,3),(4))$ & $((2,2,3,2,2),(3,4))$ & $((3,2,2,3,2),(4,3))$ \\
    5 & $((2,3,3),(3,4))$ & $((2,2,2),(4,2))$ & $((3,2,3,2,2),(3,4))$ \\
    6 & $((3,2,3,2),(2,4,3))$ & $((2,2,2,2),(4))$ & $((3,2,2),(4,2))$ \\
    7 & $((3,3,2,2),(2,3,4))$ & $((2,2,2),(3))$ & $((3,2,2,2),(4))$ \\
    8 & $((3,2),(2,4,2))$ & $((2),(2))$ & $((3,2,2),(3))$ \\
    9 & $((3,2,2),(2,4))$ & -- & $((3),(2))$ \\
    10 & $((2,3),(3,2))$ & -- & -- \\
    11 & $((2,2,2,3),(4,2,2))$ & -- & -- \\
    12 & $((3),(2,2,3))$ & -- & -- \\
    13 & $((2,2,3,3),(3,2,4))$ & -- & -- \\
    14 & $(\emptyset,(2,2))$ & -- & -- \\
    15 & $((2),(2))$ & -- & -- \\
    \bottomrule
    \end{tabular}
    \vspace{4pt}
    \caption{Definition of $\mathcal{R}_1$, $\mathcal{R}_{4/3}$ and $\mathcal{R}_4$}
    \label{tab:three}
    \end{table}
    
    By direct computation using \eqref{eq:word-recurrences}, one obtains that for any $\lambda\in\Lambda$, the consecutive interval images in the column of Table~\ref{tab:three}  intersect, with the first and last images having the required left and right endpoints of $I_\lambda$, respectively. Hence, for any $\lambda\in\Lambda$,~\eqref{eq:finite-cover} holds.
\end{proof}

Define
\begin{align*}
    J\coloneqq\left(\frac{13}{6},\frac{239}{110} \right),
    \qquad
    V_1\coloneqq\left(\frac{17}{24},\frac{159}{220} \right),
    \qquad
    V_4\coloneqq\left(\frac{157}{72},\frac{2879}{1320} \right).
\end{align*}

The following proposition identifies the local cylinder descriptions of $S_1\cap V_1$ and $S_4\cap V_4$, and shows that $J\cap S_4=\emptyset$.

\begin{prop} \label{prop:local}
    One has $J\cap S_4=\emptyset$ and 
    \begin{align*}
        S_1\cap V_1
        &=\bigl(f_{(3)}(L_{\leq3})+f_{(4,2)}(L_{\leq4})\bigr)
        \cap V_1, \\
        S_4\cap V_4
        &=\bigl(4f_{(3,2,3,3)}(L_{\leq3})+f_{(3,4,3)}(L_{\leq4})\bigr)
        \cap V_4.
    \end{align*}
\end{prop}

\begin{proof}
    Define $\mathcal{W}_1\coloneqq\{2,3\}^2\times\{2,3,4\}^2$ and $\mathcal{W}_4\coloneqq\{2,3\}^5\times\{2,3,4\}^3$. By iterating~\eqref{eq:coding-identity}, one obtains that for any $\lambda\in\{1,4\}$,
    \begin{align*}
        S_\lambda=
        \bigcup_{(u,v)\in\mathcal{W}_\lambda}
        \left(\lambda f_u(L_{\leq3})+f_v(L_{\leq4})\right).
    \end{align*}
    Define, for any $\lambda>0$ and $(u,v)\in\{2,3\}^*\times\{2,3,4\}^*$, the cylinder hull
    \begin{align*}
        B_{\lambda,u,v} \coloneqq
        \lambda f_u\left(\left[\frac25,1\right]\right)+f_v\left(\left[\frac3{11},1\right]\right).
    \end{align*}
    By direct computation using~\eqref{eq:word-recurrences}, one obtains that for any $(u,v)\in\mathcal{W}_4$, $B_{4,u,v} \cap J=\emptyset$ and
    \begin{align*}
        \{(u,v)\in\mathcal{W}_1:B_{1,u,v} \cap V_1
            \neq\emptyset\}
        &=\left\{((3,3),(4,2))\right\}, \\
        \{(u,v)\in\mathcal{W}_4:B_{4,u,v} \cap V_4
            \neq\emptyset\}
        &=\left\{((3,2,3,3,3),(3,4,3))\right\}.
    \end{align*}
    The result follows from these computations and the nesting of cylinders under word extension.
\end{proof}

\begin{proof}[Proof of Theorem~\ref{thm:1}]
    Define $G\colon\mathbb{R} \to\mathbb{R}$ and $H\colon\mathbb{R} \to\mathbb{R}$ by, for any $t\in\mathbb{R}$,
    \begin{align*}
        G(t)
        &\coloneqq \mathcal{G}_{(4,1);((3,2,3,3),(3,4,3))}(t)
        =\frac{235}{108}+\frac{t}{432},\\
        H(t)
        &\coloneqq \mathcal{G}_{(1,1);((3),(4,2))}(t)
        =\frac58+\frac{t}{24}.
    \end{align*}
    By Proposition~\ref{prop:local} and \eqref{eq:relative-affine},
    \begin{align} \label{eq:local-identities}
        S_1\cap V_1=H(S_4)\cap V_1, \qquad
        S_4\cap V_4=G(S_4)\cap V_4.
    \end{align}
    Define $\alpha\coloneqq940/431$ and $\beta\coloneqq H(\alpha)=7405/10344$. Since $\alpha\in V_4$ is the fixed point of $G$ and $G$ is an increasing contraction, one obtains $G(V_4)\subseteq V_4$. Since $J\cap S_4=\emptyset$, $G(J)\subseteq V_4\cap(-\infty,\alpha)$ and $H(V_4)\subseteq V_1$, one obtains from~\eqref{eq:local-identities} and the injectivity of $G$ and $H$ that for any $n\in\mathbb{N}$,
    \begin{align*}
        G^n(J)\cap S_4 =H(G^n(J))\cap S_1 =\emptyset.
    \end{align*}
    Since for any $n\in\mathbb{N}$ and $t\in\mathbb{R}$,
    \begin{align*}
        H(G^n(t))=\beta+\frac{t-\alpha}{24\cdot432^n},
    \end{align*}
    one obtains that for any $\varepsilon>0$, there exists $n_\varepsilon\in\mathbb{N}$ such that $\emptyset\neq H(G^{n_\varepsilon}(J))\subset(\beta-\varepsilon,\beta)\setminus S_1$.
    
    By Proposition~\ref{prop:three} and $\max{S_1}=2$, Theorem~\ref{thm:1} is proved.
\end{proof}

\section{Proof of Theorem~\ref{thm:2}}

The necessity of the weight conditions follows from the gaps between first-level cylinder hulls. For sufficiency, appending copies of the digit $2$ to the words defining the cylinders of the finite-alphabet coding set adjusts the contraction ratios of the associated affine maps while preserving the right endpoints of the cylinder hulls. The adjustment of the contraction ratios allows gaps to be covered between adjacent cylinder hulls while controlling the relative weights, thereby establishing the relative-scale covering condition.

Define, for any $k\in\mathbb{N} \setminus\{1,2\}$,
\begin{align*}
    \Lambda_k\coloneqq\left[\frac1{k(k+1)},2\right],
\end{align*}
and for any $\lambda>0$,
\begin{align*}
    S_{k,\lambda} \coloneqq\lambda L_{\leq k}+L_{\geq k}, \qquad
    I_{k,\lambda} \coloneqq\left(\lambda p_k,\lambda+p_k\right].
\end{align*}
Define, for any $d\in\{k,k+1,\ldots\}$, $b_d\coloneqq f_d(p_k)$. Note that for any $d\in\{k,k+1,\ldots\}$,
\begin{align} \label{eq:thm2_infinite_gap}
    \frac1d-b_{d+1}
    &=\frac{1-p_k}{d(d+1)},
\end{align}
and for any $j\in\{2,\ldots,k-1\}$,
\begin{align} \label{eq:thm2_finite_gap}
    f_j(p_k)-f_{j+1}(1)
    &=\frac{p_k}{j(j-1)}.
\end{align}

The following proposition establishes the necessity of the weight condition.

\begin{prop} \label{prop:thm2-necessity}
    Let $k\in\mathbb{N} \setminus\{1,2\}$ and $\lambda>0$.
    Suppose $S_{k,\lambda}=I_{k,\lambda}$.
    Then $\lambda\in\Lambda_k$.
\end{prop}

\begin{proof}
    Suppose $\lambda<1/(k(k+1))$. By~\eqref{eq:thm2_infinite_gap}, one obtains
    \begin{align*}
        \emptyset
        \neq\left(\lambda+b_{k+1},\lambda p_k+\frac1k\right]
        \subseteq I_{k,\lambda} \setminus S_{k,\lambda}.
    \end{align*}
    Suppose $\lambda>2$. By~\eqref{eq:thm2_finite_gap}, one obtains
    \begin{align*}
        \emptyset
        \neq\left(\lambda f_3(1)+p_k,\lambda f_2(p_k)\right]
        \subseteq I_{k,\lambda} \setminus S_{k,\lambda}.
    \end{align*}
\end{proof}

Define, for any $k\in\mathbb{N} \setminus\{1,2\}$, $\lambda>0$ and $w\in\{2,\ldots,k\}^*$, $X_{\lambda,w} \coloneqq\lambda f_w(1)$ and $s_{\lambda,w} \coloneqq\lambda r_w$, and for any $k\in\mathbb{N} \setminus\{1,2\}$ and $d\in\{k,k+1,\ldots\}$,
\begin{align*}
    I_{k,\lambda;w,d}
    \coloneqq\mathcal{G}_{(\lambda,1);(w,(d))} \left(I_{k,\lambda r_wd(d-1)} \right)
    =\left(\lambda f_w(p_k)+\frac1d,\lambda f_w(1)+b_d\right].
\end{align*}
Define, for any $k\in\mathbb{N} \setminus\{1,2\}$,
\begin{align*}
    \mathfrak{A}_k
    \coloneqq
    \left\{(u,d,\lambda)
    \in\{2,\ldots,k\}^*
    \times\{k,k+1,\ldots\} \times\mathbb{R}^+:
    \lambda r_ud(d-1)\in\Lambda_k\right\},
\end{align*}
and for any $\lambda>0$,
\begin{align*}
    U_{k,\lambda}
    \coloneqq
    \bigcup_{(u,d,\lambda)\in\mathfrak{A}_k}I_{k,\lambda;u,d}.
\end{align*}

The following proposition establishes a uniform interval inclusion immediately to the right of each finite-digit cylinder, together with an explicit lower bound on the length of the included interval.

\begin{prop} \label{prop:right}
Let $k\in\mathbb{N} \setminus\{1,2\}$ and $\lambda>0$.
Suppose $\lambda\in\Lambda_k$.
Then for any $w\in\{2,\ldots,k\}^*$, 
\begin{align*}
    \left(X_{\lambda,w},X_{\lambda,w}+b_{D_w} \right]\subseteq U_{k,\lambda}, \qquad
    b_{D_w} \geq\min\left\{p_k,(k+p_k)s_{\lambda,w} \right\},
\end{align*}
where $D_w\coloneqq\min\{d\in\{k,k+1,\ldots\}:s_{\lambda,w}d(d+1)\geq1\}$.
\end{prop}

\begin{proof}
Pick any $d\in\{D_w,D_w+1,\ldots\}$. There exists $n\in\mathbb{N} \cup\{0\}$ such that $1\leq s_{\lambda,w}2^{-n}d(d+1)<2$. Let $u$ be the concatenation of $w$ and $n$ copies of $2$. Since $f_2(1)=1$ and $r_2=1/2$, one obtains that $X_{\lambda,u}=X_{\lambda,w}$, $s_{\lambda,u}=s_{\lambda,w}2^{-n}$ and
\begin{align*}
    s_{\lambda,w}2^{-n}d(d-1)
    \in\left[\frac{d-1}{d+1},2\right)\subseteq\Lambda_k.
\end{align*}
By~\eqref{eq:thm2_infinite_gap},
\begin{align*}
    \frac1d-(1-p_k)s_{\lambda,w}2^{-n} \leq b_{d+1}.
\end{align*}
Hence, $\left(X_{\lambda,w}+b_{d+1},X_{\lambda,w}+b_d\right]\subseteq I_{k,\lambda;u,d} \subseteq U_{k,\lambda}$.
Since $(b_d)_{d\in\{k,k+1,\ldots\}}$ decreases from $p_k$ to $0$, one obtains
\begin{align*}
    \bigcup_{d\in\{D_w,D_w+1,\ldots\}} \left(X_{\lambda,w}+b_{d+1},X_{\lambda,w}+b_d\right]
    =\left(X_{\lambda,w},X_{\lambda,w}+b_{D_w} \right]
    \subseteq U_{k,\lambda}.
\end{align*}

If $D_w>k$, then the minimality of $D_w$ implies that $s_{\lambda,w}D_w(D_w-1)<1$ and
\begin{align*}
    b_{D_w}=\frac{D_w-1+p_k}{D_w(D_w-1)}>(D_w-1+p_k)s_{\lambda,w} \geq(k+p_k)s_{\lambda,w}.
\end{align*}
If $D_w=k$, then $b_{D_w}=p_k$. 
\end{proof}

The following proposition establishes the sufficiency of the weight condition.

\begin{prop} \label{prop:thm2-sufficiency}
    Let $k\in\mathbb{N} \setminus\{1,2\}$ and $\lambda>0$.
    Suppose $\lambda\in\Lambda_k$.
    Then $S_{k,\lambda}=I_{k,\lambda}$.
\end{prop}

\begin{proof}
    One obtains from~\eqref{eq:extrema} that for any $\lambda>0$, $S_{k,\lambda} \subseteq I_{k,\lambda}$. 
    
    Pick any $\lambda\in\Lambda_k$. Define, for any $w\in\{2,\ldots,k\}^*$, $J_w\coloneqq(\lambda f_w(p_k),X_{\lambda,w}]$. Pick any $w\in\{2,\ldots,k\}^*$. Define, for any $j\in\{2,\ldots,k-1\}$, 
    \begin{align*}
        \Delta_j
        \coloneqq X_{\lambda,(w,j)}-X_{\lambda,(w,j+1)}
        =\frac{s_{\lambda,w}}{j(j-1)}
        =\frac{j+1}{j-1}s_{\lambda,(w,j+1)}
        \leq\min{\left\{1,3s_{\lambda,(w,j+1)} \right\}}.
    \end{align*}
    By Proposition~\ref{prop:right}, for any $j\in\{2,\ldots,k-1\}$,
    \begin{align} \label{eq:adjacent-cover}
        \left(X_{\lambda,(w,j+1)},X_{\lambda,(w,j+1)}+\min\{p_k,\Delta_j\} \right]
        \subseteq U_{k,\lambda}.
    \end{align}
    By~\eqref{eq:thm2_finite_gap}, for any $j\in\{2,\ldots,k-1\}$, the gap $(X_{\lambda,(w,j+1)},\lambda f_{(w,j)}(p_k)]$ has length $p_k\Delta_j\leq\min\{p_k,\Delta_j\}$ and 
    \begin{align*}
        J_w\setminus U_{k,\lambda}
        \subseteq\bigcup_{j=2}^k\left(J_{(w,j)} \setminus U_{k,\lambda} \right).
    \end{align*}
    
    If $s_{\lambda,w} \leq2p_k$, then for any $j\in\{2,\ldots,k-1\}$, $\Delta_j\leq p_k$. By~\eqref{eq:adjacent-cover}, one obtains $(X_{\lambda,(w,k)},X_{\lambda,w}]\subseteq U_{k,\lambda}$ and $J_w\setminus U_{k,\lambda} \subseteq J_{(w,k)} \setminus U_{k,\lambda}$. Define, for any $l\in\mathbb{N} \cup\{0\}$, $v_{k,l}$ to be the concatenation of $w$ and $l$ copies of $k$. Since for any $l\in\mathbb{N} \cup\{0\}$, $s_{\lambda,v_{k,l}} \leq s_{\lambda,w} \leq2p_k$, one obtains
    \begin{align*}
        J_w\setminus U_{k,\lambda}
        \subseteq\bigcap_{l\in\mathbb{N} \cup\{0\}}J_{v_{k,l}}=\emptyset.
    \end{align*}
    
    Note that for any $n\in\mathbb{N}$ and $w\in\{2,\ldots,k\}^n$, $s_{\lambda,w} \leq\lambda2^{-n}$. Then there exists $n_\lambda\in\mathbb{N}$ such that for any $n\in\mathbb{N}$ and $w\in\{2,\ldots,k\}^n$, if $n\geq n_\lambda$ then $J_w\subseteq U_{k,\lambda}$. By backward induction, one obtains $J_\emptyset=(\lambda p_k,\lambda]\subseteq U_{k,\lambda}$. Since $\lambda k(k+1)\geq1$, one obtains $D_\emptyset=k$. By Proposition~\ref{prop:right}, one obtains $(\lambda,\lambda+p_k]\subseteq U_{k,\lambda}$.
    
    Define, for any $\lambda\in\Lambda_k$,
    \begin{align*}
        \mathcal{R}_\lambda
        \coloneqq\left\{(u,d)\in\{2,\ldots,k\}^*\times\{k,k+1,\ldots\}:\lambda r_ud(d-1)\in\Lambda_k\right\}.
    \end{align*}
    Since $\Lambda_k$ is compact in $\mathbb{R}^+$ and the second coordinate of every element in $\mathcal{R}_\lambda$ is nonempty, the relative-scale contraction condition in Lemma~\ref{lem:relative-cover} is satisfied.
    Since $I_{k,\lambda} \subseteq U_{k,\lambda}$, the relative-scale covering condition is satisfied.
    By Lemma~\ref{lem:relative-cover}, one obtains $I_{k,\lambda} \subseteq S_{k,\lambda}$.
\end{proof}

\begin{proof}[Proof of Theorem~\ref{thm:2}]
    If $k=2$, the result follows immediately from the fact that $L_{\leq2}=\{1\}$ and $L_{\geq2}=(0,1]$. If $k\geq3$, the result follows from Propositions~\ref{prop:thm2-necessity} and~\ref{prop:thm2-sufficiency}.
\end{proof}

\section{Proof of Theorem~\ref{thm:3}}

The proof proceeds by normalising the target value to $1$ and studying the evolution of the normalised weights under cylinder refinement. Successive greedy refinements alternate between two suitably chosen regions of the weight space. Successive greedy refinements alternate between two suitably chosen regions of the weight space. Quantitative conditions for entering either of the two admissible regions then yield the interval inclusions stated in the theorem. The cases involving a lower digit bound of $2$ are treated separately using the interval thickening principle.

Let $k_1,k_2\in\mathbb{N} \setminus\{1\}$. Define, for any $d_1\in\{k_1,k_1+1,\ldots\}$, the first-coordinate refinement map $\Phi_{1,d_1} \colon(0,d_1)\times\mathbb{R}^+ \to(0,+\infty)^2$ by, for any $(a_1,a_2)\in(0,d_1)\times\mathbb{R}^+$,
\begin{align*}
    \Phi_{1,d_1}(a_1,a_2)
    &\coloneqq
    \left(\frac{a_1}{(d_1-1)(d_1-a_1)},\frac{a_2d_1}{d_1-a_1} \right).
\end{align*}
Define, for any $d_2\in\{k_2,k_2+1,\ldots\}$, the second-coordinate refinement map $\Phi_{2,d_2} \colon\mathbb{R}^+\times(0,d_2) \to(0,+\infty)^2$ by, for any $(a_1,a_2)\in\mathbb{R}^+\times(0,d_2)$,
\begin{align*}
    \Phi_{2,d_2}(a_1,a_2)
    &\coloneqq\left(\frac{a_1d_2}{d_2-a_2},\frac{a_2}{(d_2-1)(d_2-a_2)} \right).
\end{align*}

For any $(a_1,a_2)\in(0,+\infty)^2$, the state $(a_1,a_2)$ is said to be admissible if $1\in a_1L_{\geq k_1}+a_2L_{\geq k_2}$. The following proposition shows that admissibility of a refined state implies admissibility of the original state.

\begin{prop} \label{prop:refinement}
    For any $i\in\{1,2\}$, $d\in\{k_i,k_i+1,\ldots\}$ and $(a_1,a_2)\in(0,+\infty)^2$, if $a_i<d$ and $\Phi_{i,d}(a_1,a_2)$ is admissible, then $(a_1,a_2)$ is admissible.
\end{prop}

\begin{proof}
    By symmetry, one assumes $i=1$. Suppose there exist $u_1\in L_{\geq k_1}$ and $u_2\in L_{\geq k_2}$ such that
    \begin{align*}
        \frac{a_1}{(d-1)(d-a_1)}u_1+\frac{a_2d}{d-a_1}u_2=1.
    \end{align*}
    Then $f_{d}(u_1)\in L_{\geq k_1}$ and $a_1f_{d}(u_1)+a_2u_2=1$.
\end{proof}

Define $M_1\coloneqq\max\{k_2-1,k_1-2\}$, $M_2\coloneqq\max\{k_1-1,k_2-2\}$ and
\begin{align*}
    \mathcal{R}_1
    &\coloneqq\left\{(a_1,a_2)\in[k_1-1,+\infty)\times\mathbb{R}^+:a_2(a_1+1)\geq M_1\right\},\\
    \mathcal{R}_2
    &\coloneqq\left\{(a_1,a_2)\in\mathbb{R}^+\times[k_2-1,+\infty):a_1(a_2+1)\geq M_2\right\}.
\end{align*}

The following proposition shows that the greedy refinement maps each region into the other.

\begin{prop} \label{prop:greedy-refinement}
    For any $i\in\{1,2\}$ and $(a_1,a_2)\in\mathcal{R}_i$, $\lfloor a_i\rfloor+1\geq k_i$ and $\Phi_{i,\lfloor a_i\rfloor+1}(a_1,a_2)\in\mathcal{R}_{3-i}$.
\end{prop}

\begin{proof}
    By symmetry, one assumes $i=1$. Pick any $(a_1,a_2)\in\mathcal{R}_1$. Define $d\coloneqq\lfloor{a_1} \rfloor+1$. Since $a_1\geq k_1-1$, one has $d\geq k_1$. Define $(b_1,b_2)\coloneqq\Phi_{1,d}(a_1,a_2)$. Since $d-1\leq a_1$, one obtains
    \begin{align*}
        b_1=\frac{a_1}{(d-1)(d-a_1)} \geq1, \qquad
        b_2=\frac{a_2d}{d-a_1} \geq a_2(a_1+1)\geq M_1.
    \end{align*}
    Thus, $b_2\geq k_2-1$ and $b_1(b_2+1)\geq M_1+1\geq M_2$.
    Hence, $(b_1,b_2)\in\mathcal{R}_2$.
\end{proof}

The following proposition shows that every state in $\mathcal{R}_1\cup\mathcal{R}_2$ is admissible.

\begin{prop} \label{prop:regular}
    For any $(a_1,a_2)\in\mathcal{R}_1\cup\mathcal{R}_2$,
    $(a_1,a_2)$ is admissible.
\end{prop}

\begin{proof}
    Define, for any $(a_1,a_2)\in(0,+\infty)^2$,
    \begin{align*}
        T_{(a_1,a_2)}
        \coloneqq
        \left\{t>0:\left(\frac{a_1}{t},\frac{a_2}{t} \right)\in\mathcal{R}_1\cup\mathcal {R}_2\right\}
        \subseteq\left(0,\max\{a_1,a_2\} \right].
    \end{align*}
    Pick any $(a_1,a_2)\in(0,+\infty)^2$ and $t\in T_{(a_1,a_2)}$. By interchanging the two coordinates and the corresponding digit bounds if necessary, one assumes that $(a_1/t,a_2/t)\in\mathcal{R}_1$. Define
    \begin{align*}
        d_1\coloneqq\left\lfloor\frac{a_1}{t} \right\rfloor+1,\qquad
        d_2\coloneqq\left\lfloor\frac{a_2}{t-a_1/d_1} \right\rfloor+1.
    \end{align*}
    By applying Proposition~\ref{prop:greedy-refinement} twice, one obtains
    \begin{align*}
        (\Phi_{2,d_2} \circ\Phi_{1,d_1})\left(\frac{a_1}{t},\frac{a_2}{t} \right)
        =\frac{(a_1r_{d_1},a_2r_{d_2})}{t-a_1/d_1-a_2/d_2} \in\mathcal{R}_1.
    \end{align*}
    Thus, $t-a_1/d_1-a_2/d_2\in T_{(a_1r_{d_1},a_2r_{d_2})}$. Since $r_{d_1},r_{d_2} \leq1/2$, one obtains from Lemma~\ref{lem:cover} that $T_{(a_1,a_2)} \subseteq a_1L_{\geq k_1}+a_2L_{\geq k_2}$. In particular, if $(a_1,a_2)\in\mathcal{R}_1\cup\mathcal{R}_2$ then $1\in T_{(a_1,a_2)}$ and $1\in a_1L_{\geq k_1}+a_2L_{\geq k_2}$.
\end{proof}

In the unweighted case with equal lower digit bounds, the following proposition gives a sharper explicit interval inclusion than the bound obtained by Davis~\cite{Davis3}.

\begin{prop} \label{prop:direct-bound}
    For any $k\in\mathbb{N} \setminus\{1,2\}$,
    \begin{align*}
        \left(0,\frac1k+\frac{2}{\sqrt{1+4k(k-1)^2}-1} \right]
        \subseteq L_{\geq k}+L_{\geq k}.
    \end{align*}
\end{prop}

\begin{proof}
    Let $k_1=k_2=k$. Pick any
    \begin{align*}
        0<s\leq\frac{2}{\sqrt{1+4k(k-1)^2}-1}.
    \end{align*}
    Note that $s\leq1/(k-1)$ and $k(k-1)^2s^2\leq1+s$. By the definitions of $\Phi_{1,k}$ and $\mathcal{R}_2$,
    \begin{align*}
        \Phi_{1,k} \left(\frac{1}{1/k+s},\frac{1}{1/k+s} \right)
        =\left(\frac1{k(k-1)s},\frac{1}{s} \right)\in\mathcal{R}_2.
    \end{align*}
    By Propositions~\ref{prop:refinement} and~\ref{prop:regular},
    \begin{align*}
        \left(\frac{1}{k},\frac{1}{k}+\frac{2}{\sqrt{1+4k(k-1)^2}-1} \right]
        \subseteq L_{\geq k}+L_{\geq k}.
    \end{align*}
    For any $0<t\leq1/(k-1)$, $(1/t,1/t)\in\mathcal{R}_1$. By Proposition~\ref{prop:regular}, one obtains 
    \begin{align*}
        \left(0,\frac{1}{k-1} \right]\subseteq L_{\geq k}+L_{\geq k}.
    \end{align*}
\end{proof}

Define, for any $k_1,k_2\in\mathbb{N} \setminus\{1\}$, $Q_{k_1,k_2} \colon(0,+\infty)^{2} \to\mathbb{R}^+$ by, for any $(a_1,a_2)\in(0,+\infty)^{2}$, 
\begin{align*}
    Q_{k_1,k_2}(a_1,a_2)
    \coloneqq\frac{k_1+k_2-4}{a_1a_2}+\frac{(k_1+k_2-5)^2}{(a_1+a_2)^2}.
\end{align*}

The following proposition gives a one-step criterion ensuring that any state satisfying the quantitative condition can be mapped by a single refinement into one of the two admissible regions.

\begin{prop} \label{prop:one-step}
    Suppose $k_1,k_2\geq3$. For any $(a_1,a_2)\in(0,+\infty)^{2}$, if $Q_{k_1,k_2}(a_1,a_2)\leq1$ then there exist $i\in\{1,2\}$ and $d\in\{k_i,k_i+1,\ldots\} \cap(a_i,+\infty)$ such that $\Phi_{i,d}(a_1,a_2)\in\mathcal{R}_{3-i}$.
\end{prop}

\begin{proof}
    Since $Q_{k_1,k_2}(a_1,a_2)\leq1$ and
    \begin{align*}
        Q_{k_1,k_2}(a_1,a_2)
        \geq\max\left\{\frac{k_1+k_2-4}{a_1a_2},\frac{(k_1+k_2-3)^2}{(a_1+a_2)^2} \right\},
    \end{align*}
    one obtains that $a_1a_2\geq k_1+k_2-4\geq\max\{M_1,M_2\}$ and $a_1+a_2\geq k_1+k_2-3$. If $a_1\geq k_1-1$ or $a_2\geq k_2-1$, then $(a_1,a_2)\in\mathcal{R}_1\cup\mathcal{R}_2$, and the conclusion follows from Proposition~\ref{prop:greedy-refinement}. Otherwise, one obtains $k_1-1-a_1>0$, $k_2-1-a_2>0$ and $(k_1-1-a_1)+(k_2-1-a_2)\leq1$. Thus, there exists $i\in\{1,2\}$ such that $0<k_i-1-a_i\leq1/2$.
    
    Suppose $k_1,k_2\geq4$ or $k_1=k_2=3$. By symmetry, one assumes $x\coloneqq k_1-a_1\in(1,3/2]$. Define $(b_1,b_2)\coloneqq\Phi_{1,k_1}(a_1,a_2)$. Since $a_2\geq k_2-3+x$, one obtains
    \begin{align*}
        b_1=\frac{a_1}{(k_1-1)x} \geq\frac12,
        \qquad
        b_2=\frac{k_1a_2}{x} \geq2k_2-3.
    \end{align*}
    Thus, $b_2\geq k_2-1$ and $b_1(b_2+1)\geq k_2-1$. If $k_1>k_2$, then $k_2\geq4$, $a_2\geq1+x\geq x^2$ and
    \begin{align*}
        b_1b_2\geq\frac{k_1a_1}{k_1-1}
        \geq\frac{k_1(k_1-3/2)}{k_1-1}
        \geq k_1-1.
    \end{align*}
    Hence, $b_1(b_2+1)\geq M_2$ and $(b_1,b_2)\in\mathcal{R}_2$.
    
    Suppose $k_1=3<k_2$ or $k_2=3<k_1$. By symmetry, one assumes $k_1=3<k_2$. Since $a_2<k_2-1\leq a_1a_2$, one obtains $1<a_1<2$. Since $Q_{k_1,k_2}(a_1,a_2)\leq1$ and $a_2<k_1+k_2-4$, one obtains
    \begin{align*}
        k_1+k_2-5
        \leq(a_1+a_2)\sqrt{1-\frac{k_1+k_2-4}{a_1a_2}}
        <(a_1+a_2)\sqrt{1-\frac{1}{a_1}}.
    \end{align*}
    By the AM--GM inequality,
    \begin{align*}
        3\left(1-\frac{1}{a_1} \right)+\frac{2}{3} \left(1-\frac{1}{a_1} \right)^{-1/2}
        \geq3^{2/3}>2.
    \end{align*}
    Thus,
    \begin{align*}
        k_1+k_2-5
        <\frac{2a_1(a_1+a_2)}{3(3-a_1)}.
    \end{align*}
    Define $(b_1,b_2)\coloneqq\Phi_{1,3}(a_1,a_2)$. Since $4a_1(3-a_1)\leq9$, one obtains
    \begin{align*}
        b_1=\frac{a_1}{2(3-a_1)},\qquad
        b_2=\frac{3a_2}{3-a_1} \geq\frac{4a_1a_2}{3} \geq k_1+k_2-4,
    \end{align*}
    and
    \begin{align*}
        b_2+1-\frac{4}{3}(a_1+a_2)
        =\frac{(4a_1-3)(a_1+a_2-3)}{3(3-a_1)} \geq0.
    \end{align*}
    Therefore,
    \begin{align*}
        b_1(b_2+1)
        \geq\frac{2a_1(a_1+a_2)}{3(3-a_1)}
        >k_1+k_2-5=M_2,
    \end{align*}
    and $(b_1,b_2)\in\mathcal{R}_2$.
\end{proof}

\begin{proof}[Proof of Theorem~\ref{thm:3}]
    Define, for any $\lambda>0$,
    \begin{align*}
        R_\lambda
        \coloneqq \frac{1}{\sqrt{Q_{k_1,k_2}(\lambda,1)}}
        =\frac{\lambda+1}{\sqrt{(k_1+k_2-4+\lambda)(k_1+k_2-4+1/\lambda)}}.
    \end{align*}
    
    Suppose $k_1,k_2\geq3$. Pick any $t\in(0,R_\lambda]$. Note that
    \begin{align*}
        Q_{k_1,k_2} \left(\frac{\lambda}{t},\frac{1}{t} \right)
        =\left(\frac{t}{R_\lambda} \right)^2\leq1.
    \end{align*}
    By Propositions~\ref{prop:refinement},
    \ref{prop:regular} and~\ref{prop:one-step}, $(\lambda/t,1/t)$ is admissible and $t\in\lambda L_{\geq k_1}+L_{\geq k_2}$.
    
    Suppose exactly one of $k_1$ and $k_2$ equals $2$. By
    \begin{align*}
        \lambda L_{\geq k_1}+L_{\geq k_2}
        =\lambda(\lambda^{-1}L_{\geq k_2}+L_{\geq k_1})
    \end{align*}
    and $R_\lambda=\lambda R_{1/\lambda}$, one assumes $k_1=2<k_2$. Define, for any $d\in\{k_2,k_2+1,\ldots\}$,
    \begin{align*}
        b_d\coloneqq f_d(p_{k_2}),\qquad
        g_d\coloneqq\frac1d-b_{d+1}=\frac{1-p_{k_2}}{d(d+1)}.
    \end{align*}
    Define $G\coloneqq g_{k_2}$ and $D\coloneqq\min\{d\geq k_2:g_d\leq\lambda\} \geq k_2\geq3$. Since
    \begin{align*}
        \frac{D-1}{D+1} \geq\frac{1}{k_2(k_2+1)},
    \end{align*}
    one obtains $\lambda\geq g_D\geq Gr_D=G\sup_{d\in\{D,D+1,\ldots\}}r_d$.
    By Lemma~\ref{lem:thickening}, one obtains $(0,\lambda+b_D]\subseteq\lambda L_{\geq2}+L_{\geq k_2}$. By the minimality of $D$, either $b_D=p_{k_2}$ or 
    \begin{align*}
        D(D-1)<\frac{1-p_{k_2}}{\lambda}.
    \end{align*}
    By the AM--GM inequality, one obtains 
    \begin{align*}
        b_D=\frac{p_{k_2}}{D-1}+\frac{1-p_{k_2}}{D}
        \geq2\sqrt{\frac{p_{k_2}(1-p_{k_2})}{D(D-1)}}.
    \end{align*}
    Thus, 
    \begin{align*}
        b_D\geq\min\left\{p_{k_2},2\sqrt{p_{k_2} \lambda} \right\}.
    \end{align*}
    By the AM--GM inequality, one obtains 
    \begin{align*}
        \lambda+b_D
        \geq\min\left\{\lambda+p_{k_2},\lambda+2\sqrt{p_{k_2} \lambda} \right\}
        \geq2\sqrt{p_{k_2} \lambda}.
    \end{align*}
    Since $1/(4p_{k_2})<k_2/4\leq (k_1+k_2-4)$, one obtains $R_\lambda\leq\sqrt{\lambda/(k_1+k_2-4)} \leq2\sqrt{p_{k_2} \lambda} \leq \lambda+b_D$ and $(0,R_\lambda]\subseteq\lambda L_{\geq2}+L_{\geq k_2}$.
    
    Suppose $k_1=k_2=2$. Since $L_{\geq2}=(0,1]$, for any $\lambda>0$, $\lambda L_{\geq2}+L_{\geq2}=(0,\lambda+1]$.
\end{proof}

\bibliographystyle{siam}
\bibliography{name}

@article{Steinhaus,
  author  = {Steinhaus, Hugo},
  title   = {Sur les distances des points dans les ensembles de mesure positive},
  journal = {Fund. Math.},
  year    = {1920},
  volume  = {1},
  number  = {1},
  pages   = {93--104},
  doi     = {10.4064/fm-1-1-93-104}
}

@article{Randolph,
  author  = {Randolph, J. F.},
  title   = {Distances between points of the {Cantor} set},
  journal = {Amer. Math. Monthly},
  year    = {1940},
  volume  = {47},
  number  = {8},
  pages   = {549--551},
  doi     = {10.2307/2303836}
}

@article{Hall,
  author  = {Hall, Jr., Marshall},
  title   = {On the sum and product of continued fractions},
  journal = {Ann. of Math. (2)},
  year    = {1947},
  volume  = {48},
  number  = {4},
  pages   = {966--993},
  doi     = {10.2307/1969389}
}

@article{Cusick,
  author  = {Cusick, T. W.},
  title   = {Sums and products of continued fractions},
  journal = {Proc. Amer. Math. Soc.},
  year    = {1971},
  volume  = {27},
  number  = {1},
  pages   = {35--38},
  doi     = {10.1090/S0002-9939-1971-0269603-3}
}

@article{CusickLee,
  author  = {Cusick, T. W. and Lee, R. A.},
  title   = {Sums of sets of continued fractions},
  journal = {Proc. Amer. Math. Soc.},
  year    = {1971},
  volume  = {30},
  number  = {2},
  pages   = {241--246},
  doi     = {10.1090/S0002-9939-1971-0282924-3}
}

@article{Divis,
  author  = {Divi{\v{s}}, Bohuslav},
  title   = {On the sums of continued fractions},
  journal = {Acta Arith.},
  year    = {1973},
  volume  = {22},
  number  = {2},
  pages   = {157--173},
  doi     = {10.4064/aa-22-2-157-173}
}

@article{Hlavka,
  author  = {Hlavka, James L.},
  title   = {Results on sums of continued fractions},
  journal = {Trans. Amer. Math. Soc.},
  year    = {1975},
  volume  = {211},
  pages   = {123--134},
  doi     = {10.1090/S0002-9947-1975-0376545-X}
}

@article{AstelsThickness,
  author  = {Astels, Stephen},
  title   = {Cantor sets and numbers with restricted partial quotients},
  journal = {Trans. Amer. Math. Soc.},
  year    = {2000},
  volume  = {352},
  number  = {1},
  pages   = {133--170},
  doi     = {10.1090/S0002-9947-99-02272-2}
}

@article{Astels,
  author  = {Astels, Stephen},
  title   = {Sums of numbers with small partial quotients {II}},
  journal = {J. Number Theory},
  year    = {2001},
  volume  = {91},
  number  = {2},
  pages   = {187--205},
  doi     = {10.1006/jnth.2001.2678}
}

@article{Astels2002,
  author  = {Astels, Stephen},
  title   = {Sums of numbers with small partial quotients},
  journal = {Proc. Amer. Math. Soc.},
  year    = {2002},
  volume  = {130},
  number  = {3},
  pages   = {637--642},
  doi     = {10.1090/S0002-9939-01-06136-6}
}

@book{DajaniKraaikamp,
  author    = {Dajani, Karma and Kraaikamp, Cor},
  title     = {Ergodic Theory of Numbers},
  series    = {Carus Mathematical Monographs},
  volume    = {29},
  publisher = {Mathematical Association of America},
  address   = {Washington, DC},
  year      = {2002},
  isbn      = {978-0-88385-034-3},
  doi       = {10.5948/UPO9781614440277}
}

@article{MoreiraPourbarat,
  author  = {Honary, Bahman and Moreira, Carlos G. and Pourbarat, Mahdi},
  title   = {Stable intersections of affine {Cantor} sets},
  journal = {Bull. Braz. Math. Soc. (N.S.)},
  year    = {2005},
  volume  = {36},
  number  = {3},
  pages   = {363--378},
  doi     = {10.1007/s00574-005-0044-0}
}

@misc{Brouwer,
  author       = {Brouwer, B. M. L.},
  title        = {Cantor sets for regular continued fractions and {L\"uroth} series},
  year         = {2024},
  howpublished = {Bachelor's thesis, Delft University of Technology},
  url          = {https://resolver.tudelft.nl/uuid:c59b330d-04ad-4aa8-887f-bb8926959d83}
}

@article{GayfulinNesharim,
  author        = {Gayfulin, Dmitry and Nesharim, Erez},
  title         = {Every real number is a sum of two real numbers with diverging partial quotients},
  journal       = {Israel J. Math.},
  year          = {2025},
  eprint        = {2507.04521},
  archivePrefix = {arXiv},
  primaryClass  = {math.NT},
  url           = {https://arxiv.org/abs/2507.04521},
  note          = {2025 preprint; accepted for publication, according to the author's publication list}
}

@article{Shulga,
  author        = {Shulga, Nikita},
  title         = {On a conjecture of {Cusick} on a sum of {Cantor} sets},
  journal       = {Trans. Amer. Math. Soc.},
  year          = {2026},
  volume        = {379},
  number        = {6},
  pages         = {4169--4190},
  doi           = {10.1090/tran/9613},
  eprint        = {2411.17379},
  archivePrefix = {arXiv},
  primaryClass  = {math.NT}
}

@article{GL,
  author        = {Gravgaard, Maiken and Lee, Ying Wai},
  title         = {Decomposition of real numbers into sums of {L\"uroth} sets},
  journal       = {Int. J. Number Theory},
  year          = {2026},
  volume        = {22},
  number        = {8},
  pages         = {1931--1968},
  doi           = {10.1142/S1793042126500958},
  eprint        = {2506.12513v2},
  archivePrefix = {arXiv},
  primaryClass  = {math.NT},
  url           = {https://arxiv.org/abs/2506.12513v2}
}

@misc{Davis1,
  author       = {Davis, Cinna},
  title        = {{Gravgaard--Lee}'s mixed {L\"uroth} sumset conjecture},
  year         = {2026},
  howpublished = {Solved Conjectures},
  url          = {https://itsdavis.com/solved-conjectures/results/gravgaard-lee-mixed-luroth/proof/},
  note         = {Online proof; {Lean} formalisation: \url{https://github.com/1337isnot1337/solved-conjectures/blob/main/lean/Conjectures/GravgaardLeeMixedLuroth.lean}; accessed 14 December 2026},
  urldate      = {2026-12-14}
}

@misc{Davis2,
  author       = {Davis, Cinna},
  title        = {{Gravgaard--Lee}'s mixed upper/lower {L\"uroth} conjecture},
  year         = {2026},
  howpublished = {Solved Conjectures},
  url          = {https://itsdavis.com/solved-conjectures/results/gravgaard-lee-upper-lower-luroth/proof/},
  note         = {Online proof; {Lean} formalisation: \url{https://itsdavis.com/solved-conjectures/results/gravgaard-lee-upper-lower-luroth/formalization/}; accessed 14 December 2026},
  urldate      = {2026-12-14}
}

@misc{DavisRefinement,
  author       = {Davis, Cinna},
  title        = {{Gravgaard--Lee}'s mixed upper/lower {L\"uroth} conjecture: a direct interval refinement},
  year         = {2026},
  howpublished = {Solved Conjectures},
  url          = {https://itsdavis.com/solved-conjectures/results/gravgaard-lee-upper-lower-luroth/direct-refinement/},
  note         = {Online proof; accessed 14 December 2026},
  urldate      = {2026-12-14}
}

@misc{Davis3,
  author       = {Davis, Cinna},
  title        = {{Gravgaard--Lee}'s large-digit {L\"uroth} sumset conjecture},
  year         = {2026},
  howpublished = {Solved Conjectures},
  url          = {https://itsdavis.com/solved-conjectures/results/gravgaard-lee-large-luroth/proof/},
  note         = {Online proof; {Lean} formalisation: \url{https://github.com/1337isnot1337/solved-conjectures/blob/main/lean/Conjectures/GravgaardLeeLargeLuroth.lean}; accessed 14 December 2026},
  urldate      = {2026-12-14}
}

\end{document}